\documentclass[11pt,a4paper]{amsart}

\usepackage[margin=65.28bp]{geometry}
\usepackage{mathtools,amsmath,amssymb,amsthm,dsfont,enumitem}
\usepackage[colorlinks,linkcolor=blue,anchorcolor=blue,citecolor=blue]{hyperref}

\newcommand{\NN}{\mathbb{N}}
\newcommand{\ZZ}{\mathbb{Z}}
\newcommand{\CB}{\mathcal{B}}
\newcommand{\CD}{\mathcal{D}}
\newcommand{\CM}{\mathcal{M}}
\newcommand{\CN}{\mathcal{N}}
\newcommand{\CS}{\mathcal{S}}
\DeclareMathOperator{\1}{\mathds{1}}

\theoremstyle{plain}
\newtheorem{theorem}{Theorem}[section]
\newtheorem{corollary}[theorem]{Corollary}
\newtheorem{lemma}[theorem]{Lemma}
\newtheorem{proposition}[theorem]{Proposition}

\numberwithin{equation}{section}

\hypersetup{
    pdftitle  = {Discrepancy of sums of real powers and second-moment estimates},
    pdfauthor = {Hongliang Wang}
}

\allowdisplaybreaks

\title[Discrepancy and second-moment estimates]{Discrepancy of sums of real powers\\and second-moment estimates}

\author{Hongliang Wang}
\address{Department of Mathematics and Statistics, University of Turku, Turku, Finland}
\email{hongliang.wang00@gmail.com}

\begin{document}

\begin{abstract}
We study the distribution modulo one of the $k$-fold sums of the sequence $(\alpha n^\theta)_{n\in\NN}$ for $\alpha>0$ and $0<\theta<1/2$. The Erd\H{o}s--Tur\'{a}n inequality relates the discrepancy of these sums to weighted $k$-th moments of exponential sums with phase $\alpha hn^\theta$, where $h\in\NN$. For $0<\theta<43/117$, we establish a sharp upper bound for the second moment uniformly over all frequency ranges, drawing on both the Poissonian pair correlation result of Radziwi{\l}{\l} and Shubin for the same sequence and the machinery developed in its proof. Combining this estimate with exponent-pair bounds, we obtain a general discrepancy bound for every integer $k\geq2$ in the same range of $\theta$. In particular, we determine the correct order of magnitude of the discrepancy for $k=2,3$, in analogy with the classical result for $k=1$. 
\end{abstract}

\maketitle

\tableofcontents

\section{Introduction}

Let $k\in\NN$, $\alpha>0$ and $0<\theta<1/2$. For each
$N\in\NN$, consider the $k$-fold sums
    \[
    \alpha n_1^\theta+\cdots+\alpha n_k^\theta
    \quad \text{where} \quad 1\leq n_1,\dots,n_k\leq N, 
    \]
formed from the first $N$ terms of the sequence
$(\alpha n^\theta)_{n\in\NN}$. We study their distribution modulo one as $N\to\infty$. 

For $0\leq a<b\leq1$, define the counting function 
    \[
    \CN_k(N,a,b;\theta) \coloneqq \#\left\{(n_1,\dots,n_k)\in\{1,\dots,N\}^k:\alpha(n_1^\theta+\cdots+n_k^\theta)\in[a,b)+\ZZ\right\}. 
    \]
It is classical that such $k$-fold sums are \emph{equidistributed}; that is, for any $0\leq a<b\leq1$, 
    \begin{equation}
    \label{eq:introduction equidistribution}
    \lim_{N\to\infty}\frac{\CN_k(N,a,b;\theta)}{N^k} = b-a. 
    \end{equation}
This follows from Weyl's criterion and the corresponding exponential sum estimates for $\alpha n^\theta$. 

To investigate the equidistribution quantitatively, we introduce the associated \emph{discrepancy} 
    \[
    \CD_k(N;\theta) \coloneqq \sup_{0\leq a<b\leq1}\left|\frac{\CN_k(N,a,b;\theta)}{N^k}-(b-a)\right|. 
    \]
The equidistribution statement~\eqref{eq:introduction equidistribution} is equivalent to $\CD_k(N;\theta)\to0$ as $N\to\infty$, and the natural next problem is to obtain a quantitative bound for $\CD_k(N;\theta)$. For general background on equidistribution and discrepancy, see, for example,~\cite{KN74}. 

By the Erd\H{o}s--Tur\'{a}n inequality, the discrepancy problem naturally leads to the study of moments of exponential sums. We write $e(t)\coloneqq\exp(2\pi it)$ and use $n\sim N$ for $N<n\leq2N$. For dyadic parameters $H,N\geq1$, which are allowed to be real, define the exponential sum 
    \[
    \CS(h,N;\theta) \coloneqq \sum_{n\sim N}e(\alpha hn^\theta)
    \]
and its $k$-th moment 
    \[
    \CM_k(H,N;\theta) \coloneqq \sum_{h\sim H}|\CS(h,N;\theta)|^k. 
    \]
The precise reduction of the discrepancy problem to bounding these moments is given in Section~\ref{sec:discrepancy}. Our main analytic result is a sharp upper bound for the second moment $\CM_2(H,N;\theta)$. We illustrate the use of this estimate by combining it with exponent-pair bounds to obtain a general upper bound for the discrepancy $\CD_k(N;\theta)$. 

Throughout the paper, $\alpha>0$ is fixed, and we suppress dependence on $\alpha$ in function notation and implied constants. The range of $\theta$ is specified in each statement, and dependence on $\theta$ is retained where relevant. 

\subsection{Second-moment estimate}

The behaviour of the exponential sums varies considerably with the size of $h$ relative to $N$. Our main technical theorem gives the following sharp upper bound for the second moment, uniformly over all frequency ranges. 

\begin{theorem}
\label{thm:second moment}
Let $0<\theta<43/117$. Then, uniformly for $H\geq1$, 
    \[
    \CM_2(H,N;\theta) \ll_\theta HN+\frac{N^{2-2\theta}}{H}. 
    \]
\end{theorem}

The two terms describe different frequency scales for $H$ relative to $N$. When $H=o(N^{1/2-\theta})$, a standard asymptotic evaluation gives, uniformly for $h\sim H$, 
    \[
    |\CS(h,N;\theta)| \asymp_\theta \frac{N^{1-\theta}}{h},
    \]
and hence 
    \[
    \CM_2(H,N;\theta) \asymp_\theta \frac{N^{2-2\theta}}{H}. 
    \]
On the other hand, for fixed integral $N$, orthogonality of the additive characters gives 
    \[
    \lim_{H\to\infty}\frac{\CM_2(H,N;\theta)}{H} = \#\{n_1,n_2\sim N:\alpha(n_1^\theta-n_2^\theta)\in\ZZ\}, 
    \]
and the diagonal contribution from $n_1=n_2$ alone is $N$. Thus, the term $HN$ is unavoidable in an estimate uniform in $H$. 

The upper threshold $43/117$ in Theorem~\ref{thm:second moment} originates in the work of Radziwi{\l}{\l} and Shubin~\cite{RS24} on Poissonian pair correlation for $(\alpha n^\theta)_{n\in\NN}$. At large frequencies, we exploit the close connection between the second moment and the counting problem underlying pair correlation, while adapting part of their argument to treat intermediate frequencies. Further details are given in Section~\ref{sec:overview}. 

A closely related problem was studied by Xiao~\cite{X26+}, who investigated the discrepancy of $k$-fold sums of square roots, corresponding to the case $\alpha=1$ and $\theta=1/2$ in our setting. In particular, Xiao~\cite[Theorem~1.1]{X26+} establishes the corresponding second-moment bound 
    \[
    \CM_2(H,N;1/2) \ll_{\delta,\varepsilon} HN^{1+\varepsilon}, 
    \]
uniformly for $H\geq N^{1/2+\delta}$, for any fixed $\delta,\varepsilon>0$. He also establishes a fourth-moment estimate over a shorter frequency range. His approach to estimating the moments, however, relies substantially on the special structure of square roots and differs from the methods used in this paper. 

\subsection{Discrepancy bound}

We now return to the discrepancy problem. The case $k=1$ for the sequence $(\alpha n^\theta)_{n\in\NN}$ was first studied by Behnke~\cite{B1924}; see Baxa and Schoi{\ss}engeier~\cite{BS98} for this historical attribution. Niederreiter~\cite{N71} later proved the sharp upper bound, for $0<\theta<1/2$, 
    \[
    \CD_1(N;\theta) \ll_\theta N^{-\theta}. 
    \]
The problem was subsequently investigated in greater detail by Schoi{\ss}engeier~\cite{S81}. 

We seek to extend the classical result to higher values of $k$. The Erd\H{o}s--Tur\'{a}n inequality essentially reduces the discrepancy problem for $k$-fold sums to bounding the $k$-th powers of the normalised exponential sums associated with the original sequence. Heuristically, this suggests that the discrepancy should decay as $N^{-k\theta}$, corresponding to the $k$-th power of the discrepancy bound for $k=1$. Combining the second-moment estimate in Theorem~\ref{thm:second moment} with pointwise exponential-sum estimates furnished by exponent pairs (see, for example,~\cite[Section~3.3]{GK91}), we readily obtain a general discrepancy bound. In view of the independent interest of the discrepancy problem, we state this bound as a separate theorem. 

\begin{theorem}
\label{thm:discrepancy}
Let $k\geq2$, $0<\theta<43/117$ and $(\kappa,\lambda)$ be an exponent pair. Then 
    \[
    \CD_k(N;\theta) \ll_{k,\theta,\kappa,\lambda} N^{-\rho_{k,\theta}(\kappa,\lambda)}, 
    \]
where 
    \[
    \rho_{k,\theta}(\kappa,\lambda) \coloneqq \min\left\{k\theta,\frac{k-1-(k-2)(\lambda-\kappa(1-\theta))}{1+\kappa(k-2)}\right\}. 
    \]
\end{theorem}

We first note that the discrepancy cannot decay faster than $N^{-k\theta}$. Indeed, for any $k\geq1$ and $0<\theta<1/2$, a standard lower bound for discrepancy in terms of the first Fourier coefficient (see, for example,~\cite[Chapter~2, Corollary~5.1]{KN74}), together with elementary exponential-sum estimates, gives 
    \[
    \CD_k(N;\theta) \gg \frac{1}{N^k}\left|\sum_{n\leq N}e(\alpha n^\theta)\right|^k \asymp_{k,\theta} N^{-k\theta}. 
    \]

Combining this lower bound with Theorem~\ref{thm:discrepancy}, we establish the correct order of magnitude of the discrepancy in the following ranges of $\theta$. 

\begin{corollary}
\label{cor:range}
Let $k\geq2$ and $(\kappa,\lambda)$ be an exponent pair. Then 
    \[
    \CD_k(N;\theta) \asymp_{k,\theta} N^{-k\theta} 
    \]
whenever 
    \begin{equation}
    \label{eq:theta range}
    0<\theta<\frac{43}{117} \quad \text{and} \quad \theta \leq \frac{1+(k-2)(1-\lambda+\kappa)}{k+\kappa(k+1)(k-2)}.
    \end{equation}
\end{corollary}

The optimal choice of exponent pair in Theorem~\ref{thm:discrepancy} and Corollary~\ref{cor:range} generally depends on both $k$ and $\theta$. We do not pursue a systematic optimisation over known exponent pairs, but refer the interested reader to Trudgian and Yang~\cite{TY25} and the more recent work of Tao, Trudgian and Yang~\cite{TTY26}. 

Nevertheless, it is instructive to consider two particular choices of exponent pairs. For the classical exponent pair $(1/2,1/2)$, the second restriction in~\eqref{eq:theta range} reduces to 
    \[
    \theta \leq \frac{2}{k+2}. 
    \]
In particular, for $k=2,3$, we obtain the correct order of magnitude throughout the range $0<\theta<43/117$. For larger values of $k$, stronger bounds can be obtained by taking, for example, Bourgain's exponent pair $(13/84+\varepsilon,55/84+\varepsilon)$~\cite{B17}. This yields, for any $\varepsilon>0$, 
    \[
    \CD_k(N;\theta) \ll_{k,\theta,\varepsilon} N^{-k\theta}+N^{-\frac{42k-13\theta(k-2)}{13k+58}+\varepsilon}, 
    \]
and hence establishes the correct order of magnitude in the range 
    \[
    0 < \theta < \min\left\{\frac{43}{117},\frac{42k}{13k^2+71k-26}\right\}. 
    \]
Among the exponent pairs recorded in the Analytic Number Theory Exponent Database~\cite{ANTEDB}, Bourgain's pair maximises the discrepancy exponent in Theorem~\ref{thm:discrepancy} for $4\leq k\leq8$ and the upper threshold for $\theta$ in Corollary~\ref{cor:range} for $4\leq k\leq10$. 

The discrepancy bound above is closely related to Xiao's result~\cite[Theorem~1.3]{X26+} for sums of square roots. In our notation, with $\alpha=1$, Xiao established that, for any $\varepsilon>0$, 
    \[
    \CD_k(N;1/2) \ll_{k,\varepsilon} N^{-\frac{71k+26}{26k+116}+\varepsilon}. 
    \]
We note that the discrepancy bound here coincides with the one obtained above upon formally setting $\theta=1/2$. This reflects the use of Bourgain's exponent pair in conjunction with a second-moment estimate in both arguments, although the methods used to establish the respective second-moment estimates are different. 

To illustrate the gain from incorporating the second-moment estimate, we compare Theorem~\ref{thm:discrepancy} with the bound obtainable using pointwise exponential-sum estimates alone. A direct application of the Erd\H{o}s--Tur\'{a}n inequality combined with exponent-pair estimates gives
    \[
    \CD_k(N;\theta) \ll_{k,\theta,\kappa,\lambda} N^{-\min\left\{k\theta,\frac{k(1-\lambda+\kappa(1-\theta))}{1+k\kappa}\right\}},
    \]
which yields the correct order of magnitude whenever 
    \[
    \theta \leq \frac{1-\lambda+\kappa}{1+(k+1)\kappa}.
    \]
A direct comparison shows that, for the same choice of exponent pair, the discrepancy bound in Theorem~\ref{thm:discrepancy} dominates that obtained from pointwise estimates alone, with strict improvement whenever the latter fails to attain the correct order of magnitude. For instance, the pair $(1/2,1/2)$ gives the correct order of magnitude for $k=3$ only in the range $0<\theta\leq1/3$ by the pointwise approach, whereas Corollary~\ref{cor:range} extends this range to $0<\theta<43/117$. 

\subsection{Methodology of AI use}

The initial draft of this paper was prepared by the author, with AI assistance primarily for proofreading, language editing and literature checks. Once the initial draft was complete, a more systematic use of AI was undertaken: the entire manuscript was supplied to ChatGPT (OpenAI, GPT-6 Astra) with the specific objective of simplifying the arguments and their presentation. This proved effective in producing a substantially more concise manuscript by reorganising the arguments, eliminating redundant calculations and streamlining the presentation of the estimates, while preserving the underlying mathematical ideas and proof strategies. 

A representative example is the choice of the differencing parameters $(\kappa_1,\kappa_2)$ in Section~\ref{sec:RS}. In the original draft, these parameters were kept free throughout the argument, with their values determined through an optimisation at the end, largely following the presentation of Radziwi{\l}{\l} and Shubin. In the present version, we adopt their choice of parameters at an earlier stage, without reproducing the detailed optimisation. This considerably shortens the argument, as several intermediate estimates can then be compared directly with the required bounds.

AI was also used to carry out the comparisons of exponent pairs following the discrepancy results, including searching the Analytic Number Theory Exponent Database and comparing the resulting discrepancy exponents and ranges of $\theta$. Further assistance included checking calculations and identifying points requiring further justification. The proposed modifications were reviewed individually by the author and incorporated selectively. 

\section*{Acknowledgements}

The author would like to thank Haozhe Gou, Igor Shparlinski and Andrei Shubin for valuable comments and discussions. 

The author is supported by the Research Council of Finland under grants 364214 and 370133. 

\section{Overview and exponential sum estimates}
\label{sec:overview}

The proof of the second-moment theorem is assembled from estimates in three frequency ranges, 
    \[
    H \ll_\theta N^{1-\theta}, \quad N^{1-\theta} \ll_\theta H \leq N \quad \text{and} \quad H \geq N.
    \]

For small frequencies $H\ll_\theta N^{1-\theta}$, the desired second-moment estimate follows directly from pointwise bounds, without requiring any additional cancellation over $h\sim H$. When $H$ is sufficiently small relative to $N^{1-\theta}$, the first-derivative estimate is effective, while near the transition $H\asymp_\theta N^{1-\theta}$, we instead use the second-derivative estimate. This yields the following proposition. 

\begin{proposition}[Small frequencies]
\label{prop:small frequencies}
For $0<\theta<1/2$ and $H\ll_\theta N^{1-\theta}$, 
    \[
    \CM_2(H,N;\theta) \ll_\theta HN+\frac{N^{2-2\theta}}{H}. 
    \]
\end{proposition}

For intermediate frequencies $N^{1-\theta}\ll_\theta H\leq N$, cancellation in the $h$-range becomes essential. To exploit this, we use van der Corput's $B$-process, leading to the following proposition. 

\begin{proposition}[Intermediate frequencies]
\label{prop:intermediate frequencies}
For $0<\theta<1/2$ and $N^{1-\theta}\ll_\theta H\leq N$, 
    \[
    \CM_2(H,N;\theta) \ll_\theta HN+H^{\frac{3}{2}}N^{\frac{3\theta}{2}}. 
    \]
\end{proposition}

The first term in this bound has the desired order and arises from the diagonal terms after applying van der Corput's $B$-process. The off-diagonal terms are treated by a second-derivative estimate in the $h$-variable, giving the second term above. This term is dominated by $HN$ when 
    \[
    H \leq N^{2-3\theta}. 
    \]
Consequently, we obtain the sharp bound throughout the intermediate range only for $0<\theta\leq1/3$. 

To go beyond the range accessible by the preceding argument, we turn to results on Poissonian pair correlation for the sequence $(\alpha n^\theta)_{n\in\NN}$. These results provide both the large-frequency input and, through their proofs, the additional structure needed to sharpen the second-moment estimate beyond the one-third barrier.

A sequence of distinct real numbers $(x_n)_{n\in\NN}$ is said to have \emph{Poissonian pair correlation} if, for any $s>0$, 
    \[
    \lim_{N\to\infty}\frac{1}{N}\#\left\{1\leq n_1\neq n_2\leq N:\|x_{n_1}-x_{n_2}\|\leq\frac{s}{N}\right\} = 2s, 
    \]
where $\|\cdot\|$ denotes the distance to the nearest integer. For the sequences considered here, the following deterministic result of Radziwi{\l}{\l} and Shubin~\cite{RS24} is crucial. 

\begin{theorem}[Radziwi{\l}{\l}--Shubin]
\label{thm:Radziwill-Shubin}
The sequence $(\alpha n^\theta)_{n\in\NN}$ has Poissonian pair correlation for every $\alpha>0$ and $0<\theta<43/117$. 
\end{theorem}

Expanding the square and applying a suitable smoothing in $h$, followed by Poisson summation, reduces the second moment to counting pairs $n_1,n_2\sim N$ satisfying 
    \[
    \|\alpha(n_1^\theta-n_2^\theta)\| \ll \frac{1}{H}. 
    \]
The precise argument is carried out in Section~\ref{sec:large frequencies proof} and applies equally to general sequences. In particular, if $(x_n)_{n\in\NN}$ has Poissonian pair correlation, then 
    \[
    \sum_{h\sim H}\left|\sum_{n\sim N}e(hx_n)\right|^2 \ll HN \quad \text{for} \quad H\gg N. 
    \]
The full Poissonian asymptotic is, in fact, stronger than what is needed here. We therefore obtain the following proposition. 

\begin{proposition}[Large frequencies]
\label{prop:large frequencies}
For $0<\theta<43/117$ and $H\geq N$, 
    \[
    \CM_2(H,N;\theta) \ll_\theta HN. 
    \]
\end{proposition}

Before the work of Radziwi{\l}{\l} and Shubin, Lutsko, Sourmelidis and Technau~\cite{LST25} established Poissonian pair correlation for $(\alpha n^\theta)_{n\in\NN}$ in the range $0<\theta<14/41$, using only classical Fourier-analytic techniques together with van der Corput's method for exponential sums. Combined with the small- and intermediate-frequency estimates above, this already yields the sharp second-moment bound uniformly for $H\geq1$ when $0<\theta\leq1/3$, using entirely classical methods. 

The role of Radziwi{\l}{\l} and Shubin, however, goes beyond the direct application of Poissonian pair correlation. To reach the full exponent range up to $43/117$, we make use of the substantially deeper machinery developed in their work. Adapting the relevant part of the argument gives the required estimate in the remaining portion of the intermediate-frequency regime. 

\begin{proposition}[Extended intermediate frequencies]
\label{prop:extended frequencies}
For $1/3<\theta<43/117$ and $N^{2-3\theta}\ll_\theta H\leq N$, 
    \[
    \CM_2(H,N;\theta) \ll_\theta HN. 
    \]
\end{proposition}

The preceding propositions together cover all frequency ranges for $0<\theta<43/117$, thereby yielding the second-moment theorem. 

\begin{proof}[Proof of Theorem~\ref{thm:second moment} assuming Propositions~\ref{prop:small frequencies},~\ref{prop:intermediate frequencies},~\ref{prop:large frequencies} and~\ref{prop:extended frequencies}]
Propositions~\ref{prop:small frequencies} and~\ref{prop:intermediate frequencies} give the required bound for $H\leq N$ when $0<\theta\leq1/3$, and up to $H\ll_\theta N^{2-3\theta}$ when $1/3<\theta<43/117$. In the latter case, Proposition~\ref{prop:extended frequencies} covers the remaining intermediate frequencies. Finally, Proposition~\ref{prop:large frequencies} covers $H\geq N$ throughout the given range of $\theta$. 
\end{proof}

The four propositions are proved in Sections~\ref{sec:small frequencies}--\ref{sec:RS}, respectively. Each section begins by collecting the prerequisite results and auxiliary estimates needed for the corresponding argument. In particular, Section~\ref{sec:RS} devoted to Proposition~\ref{prop:extended frequencies} contains a more detailed discussion of the Radziwi{\l}{\l}--Shubin approach and of how the relevant part of their argument is adapted to the present second-moment problem. 

Finally, in Section~\ref{sec:discrepancy}, we combine the second-moment estimate with the Erd\H{o}s--Tur\'{a}n inequality and the pointwise exponential-sum estimates furnished by exponent pairs to prove Theorem~\ref{thm:discrepancy}. 

\section{Small frequencies via derivative estimates}
\label{sec:small frequencies}

\subsection{First- and second-derivative estimates}

Many of the exponential-sum estimates used throughout the paper are standard, and we refer to the formulations given in the text of Iwaniec and Kowalski~\cite{IK04} whenever convenient. We begin with the following first-derivative estimate~\cite[Corollary~8.11]{IK04}.

\begin{lemma}
\label{lem:first derivative}
Let $f$ be a real function with $0<\lambda\leq|f'(x)|\leq1-\lambda$ and $f''(x)\neq0$ on $[a,b]$. Then 
    \[
    \sum_{a<n<b}e(f(n)) \ll \frac{1}{\lambda}. 
    \]
\end{lemma}

We also use the following second-derivative estimate~\cite[Corollary~8.13]{IK04}.

\begin{lemma}
\label{lem:second derivative mean}
Let $b-a>1$ and $f$ be a real function such that $\Lambda\leq f''(x)\leq\eta\Lambda$ on $[a,b]$ for some $\Lambda>0$ and $\eta\geq1$. Then 
    \[
    \sum_{a<n<b}e(f(n)) \ll \eta(b-a)\Lambda^{\frac{1}{2}}+\Lambda^{-\frac{1}{2}}. 
    \]
\end{lemma}

\subsection{Proof of Proposition~\ref{prop:small frequencies}}

Before turning to the proof, we record two specialisations of the preceding derivative estimates to the phase $\alpha hx^\theta$. Note that we apply these estimates to half-open intervals, with the possible endpoint contributions absorbed into the resulting bounds. In particular, the first-derivative estimate is useful in the proof of the discrepancy bound in Section~\ref{sec:discrepancy}.

\begin{lemma}
\label{lem:small frequencies pointwise first}
For any $0<\theta<1$, there exists $c_\theta>0$ such that whenever $h\leq c_\theta N^{1-\theta}$, 
    \[
    \CS(h,N;\theta) \ll_\theta \frac{N^{1-\theta}}{h}. 
    \]
\end{lemma}

\begin{proof}
Let $f(x)\coloneqq\alpha hx^\theta$. Since $0<\theta<1$, we have $f''(x)<0$ and 
    \[
    f'(x) = \alpha\theta hx^{\theta-1} \asymp_\theta hN^{\theta-1}
    \]
for $x\in[N,2N]$. Choosing $c_\theta>0$ sufficiently small, we have $0<f'(x)\leq1/4$ whenever $h\leq c_\theta N^{1-\theta}$. The result therefore follows from Lemma~\ref{lem:first derivative}. 
\end{proof}

The second-derivative estimate gives a complementary pointwise bound without any restriction on the size of $h$.

\begin{lemma}
\label{lem:small frequencies pointwise second}
For any $0<\theta<1$, 
    \[
    \CS(h,N;\theta) \ll_\theta h^{\frac{1}{2}}N^{\frac{\theta}{2}}+\frac{N^{1-\frac{\theta}{2}}}{h^{\frac{1}{2}}}. 
    \]
\end{lemma}

\begin{proof}
Taking $F(x)\coloneqq-\alpha hx^\theta$, we have
    \[
    F''(x) = \alpha\theta(1-\theta)hx^{\theta-2} \asymp_\theta hN^{\theta-2}
    \]
for $x\in[N,2N]$. Applying Lemma~\ref{lem:second derivative mean} to the exponential sum with phase $F$, we obtain
    \[
    \CS(h,N;\theta) \ll_\theta N(hN^{\theta-2})^{\frac{1}{2}}+(hN^{\theta-2})^{-\frac{1}{2}} = h^{\frac{1}{2}}N^{\frac{\theta}{2}}+\frac{N^{1-\frac{\theta}{2}}}{h^{\frac{1}{2}}}. 
    \qedhere 
    \]
\end{proof}

We now prove Proposition~\ref{prop:small frequencies}. 

Let $c_\theta$ be the constant given as in Lemma~\ref{lem:small frequencies pointwise first} and assume 
    \[
    H \leq \frac{c_\theta N^{1-\theta}}{2}. 
    \]
Since $h\leq 2H\leq c_\theta N^{1-\theta}$, the lemma gives 
    \[
    \CS(h,N;\theta) \ll_\theta \frac{N^{1-\theta}}{h}. 
    \]
Squaring and summing over $h\sim H$, we obtain 
    \[
    \CM_2(H,N;\theta) \ll_\theta N^{2-2\theta}\sum_{h\sim H}\frac{1}{h^2} \ll \frac{N^{2-2\theta}}{H}. 
    \]

It remains to consider $H\asymp_\theta N^{1-\theta}$. In this range, Lemma~\ref{lem:small frequencies pointwise second} gives 
    \[
    \CS(h,N;\theta) \ll_\theta h^{\frac{1}{2}}N^{\frac{\theta}{2}} 
    \]
for $h\sim H$. Hence, 
    \[
    \CM_2(H,N;\theta) \ll_\theta H^2N^\theta \asymp_\theta HN. 
    \]

\section{Intermediate frequencies via van der Corput's \texorpdfstring{$B$}{B}-process}

\subsection{Van der Corput's \texorpdfstring{$B$}{B}-process}

We use the following form of van der Corput's $B$-process~\cite[Theorem~8.16]{IK04}. 

\begin{lemma}
\label{lem:van der Corput B process}
Let $f$ be a real function such that $\Lambda\leq f''(x)\leq\eta\Lambda$, $|f^{(3)}(x)|\leq\eta\Lambda/(b-a)$, $|f^{(4)}(x)|\leq\eta\Lambda/(b-a)^2$ on $[a,b]$ for some $\Lambda>0$ and $\eta\geq1$. Then 
    \[
    \sum_{a<n<b}e(f(n)) = \sum_{f'(a)<m<f'(b)}f''(x_m)^{-\frac{1}{2}}e\left(f(x_m)-mx_m+\frac{1}{8}\right)+R_f(a,b), 
    \]
where $x_m$ is the unique solution to $f'(x)=m$ and $R_f(a,b)$ is an error term satisfying 
    \[
    R_f(a,b) \ll \Lambda^{-\frac{1}{2}}+\eta^2\log(f'(b)-f'(a)+1). 
    \]
\end{lemma}

\subsection{Proof of Proposition~\ref{prop:intermediate frequencies}}
\label{sec:intermediate frequencies proof}

Taking $F(x)\coloneqq-\alpha hx^\theta$ and $\Lambda\coloneqq\alpha\theta(1-\theta)h(2N)^{\theta-2}$, we have 
    \[
    \Lambda \leq F''(x) \ll \Lambda, \quad |F^{(3)}(x)| \ll_\theta \frac{\Lambda}{N} \quad \text{and} \quad |F^{(4)}(x)| \ll_\theta \frac{\Lambda}{N^2} 
    \]
for $x\in[N,2N]$. By Lemma~\ref{lem:van der Corput B process}, 
    \[
    \sum_{N<n<2N}e(F(n)) = \sum_{-\alpha\theta hN^{\theta-1}<m<-\alpha\theta h(2N)^{\theta-1}}F''(x_m)^{-\frac{1}{2}}e\left(F(x_m)-mx_m+\frac{1}{8}\right)+R, 
    \]
where $x_m$ is the unique solution to $F'(x_m)=m$, and 
    \begin{align*}
    R &\ll \Lambda^{-\frac{1}{2}}+\log(F'(2N)-F'(N)+1) \\
    &\ll_\theta \frac{N^{1-\frac{\theta}{2}}}{H^{\frac{1}{2}}}+\log(HN^{\theta-1}+2) \\
    &\ll \frac{N^{1-\frac{\theta}{2}}}{H^{\frac{1}{2}}}, 
    \end{align*}
since $H\leq N$. Noting that the range of summation is negative, we make the change of variables $m\mapsto-m$ and take $x_m$ to be the unique solution to $F'(x_m)=-m$ for $-F'(2N)<m<-F'(N)$, which gives 
    \begin{align*}
    \sum_{N<n<2N}e(F(n)) &= \sum_{\alpha\theta h(2N)^{\theta-1}<m<\alpha\theta hN^{\theta-1}}F''(x_m)^{-\frac{1}{2}}e\left(F(x_m)+mx_m+\frac{1}{8}\right) \\
    &\quad +O_\theta\left(\frac{N^{1-\frac{\theta}{2}}}{H^{\frac{1}{2}}}\right). 
    \end{align*}

The stationary point $x_m$ is determined by
    \[
    \alpha\theta hx_m^{\theta-1} = m \quad \text{where} \quad x_m = \left(\frac{\alpha\theta h}{m}\right)^{\frac{1}{1-\theta}}.
    \]
Consequently,
    \[
    F(x_m)+mx_m = -\alpha(1-\theta)hx_m^\theta = -\frac{C_\theta h^{\frac{1}{1-\theta}}}{m^{\frac{\theta}{1-\theta}}} 
    \]
and
    \[
    F''(x_m)^{-\frac{1}{2}} = \frac{c_\theta h^{\frac{1}{2(1-\theta)}}}{m^{\frac{2-\theta}{2(1-\theta)}}}, 
    \]
for suitable constants $c_\theta,C_\theta>0$. It follows that 
    \[
    \overline{\CS(h,N;\theta)} = U(h)+O_\theta\left(\frac{N^{1-\frac{\theta}{2}}}{H^{\frac{1}{2}}}\right), 
    \]
where 
    \[
    U(h) \coloneqq c_\theta\sum_{\alpha\theta h(2N)^{\theta-1}<m<\alpha\theta hN^{\theta-1}}\frac{h^{\frac{1}{2(1-\theta)}}}{m^{\frac{2-\theta}{2(1-\theta)}}}e\left(-\frac{C_\theta h^{\frac{1}{1-\theta}}}{m^{\frac{\theta}{1-\theta}}}+\frac{1}{8}\right). 
    \]
Squaring and summing over $h\sim H$, we obtain
    \begin{equation}
    \label{eq:intermediate frequencies B process bound}
    \CM_2(H,N;\theta) \ll_\theta \sum_{h\sim H}|U(h)|^2+N^{2-\theta} \ll_\theta \sum_{h\sim H}|U(h)|^2+HN, 
    \end{equation}
since $H\gg_\theta N^{1-\theta}$. 

It remains to estimate 
    \[
    \sum_{h\sim H}|U(h)|^2 = \sum_{h\sim H}\sum_{\alpha\theta h(2N)^{\theta-1}<m_1,m_2<\alpha\theta hN^{\theta-1}}A(h;m_1,m_2)e\left(\phi(h;m_1,m_2)\right), 
    \]
where 
    \[
    A(h;m_1,m_2) \coloneqq \frac{c_\theta^2h^{\frac{1}{1-\theta}}}{m_1^{\frac{2-\theta}{2(1-\theta)}}m_2^{\frac{2-\theta}{2(1-\theta)}}}
    \]
and 
    \[
    \phi(h;m_1,m_2) \coloneqq -C_\theta h^{\frac{1}{1-\theta}}\left(m_1^{-\frac{\theta}{1-\theta}}-m_2^{-\frac{\theta}{1-\theta}}\right). 
    \]
Throughout the summation ranges, we have $m_1,m_2\asymp_\theta HN^{\theta-1}$, and hence
    \begin{equation}
    \label{eq:intermediate frequencies A bound}
    A(h;m_1,m_2) \asymp_\theta \frac{N^{2-\theta}}{H}.
    \end{equation}
For diagonal terms, $\phi(h;m,m)=0$, and there are $O_\theta(HN^{\theta-1})$ admissible values of $m$ for each $h\sim H$. Their total contribution is therefore
    \[
    \sum_{h\sim H}\sum_{\alpha\theta h(2N)^{\theta-1}<m<\alpha\theta hN^{\theta-1}}A(h;m,m) \ll_\theta H\cdot HN^{\theta-1}\cdot\frac{N^{2-\theta}}{H} = HN.
    \]

Now fix $m_1\neq m_2$ and write $d\coloneqq|m_1-m_2|$. Since $m_1,m_2\asymp_\theta HN^{\theta-1}$, the mean value theorem gives 
    \begin{equation}
    \label{eq:intermediate frequencies eta size}
    \left|m_1^{-\frac{\theta}{1-\theta}}-m_2^{-\frac{\theta}{1-\theta}}\right| \asymp_\theta d(HN^{\theta-1})^{-\frac{1}{1-\theta}} = \frac{dN}{H^{\frac{1}{1-\theta}}}, 
    \end{equation}
hence 
    \[
    |\phi''(h)| \asymp_\theta h^{\frac{1}{1-\theta}-2}\left|m_1^{-\frac{\theta}{1-\theta}}-m_2^{-\frac{\theta}{1-\theta}}\right| \asymp_\theta \frac{dN}{H^2}. 
    \]
By Lemma~\ref{lem:second derivative mean}, uniformly for every subinterval $I\subseteq(H,2H]$, 
    \begin{equation}
    \label{eq:intermediate frequencies phi bound}
    \sum_{h\in I}e(\phi(h)) \ll_\theta (dN)^{\frac{1}{2}}+\frac{H}{(dN)^{\frac{1}{2}}}. 
    \end{equation}
Let $J(m_1,m_2)$ denote the (possibly empty) subinterval of $(H,2H]$ for which 
    \[
    \alpha\theta h(2N)^{\theta-1}<m_1,m_2<\alpha\theta hN^{\theta-1}. 
    \]
So the contribution from each fixed $m_1\neq m_2$ is 
    \[
    \sum_{h\in J}A(h;m_1,m_2)e(\phi(h;m_1,m_2)). 
    \]
Since $A(h;m_1,m_2)$ is increasing as a function of $h$, partial summation, together with~\eqref{eq:intermediate frequencies A bound} and~\eqref{eq:intermediate frequencies phi bound}, gives
    \[
    \sum_{h\in J}A(h;m_1,m_2)e(\phi(h;m_1,m_2)) \ll_\theta \frac{N^{2-\theta}}{H}\left((dN)^{\frac{1}{2}}+\frac{H}{(dN)^{\frac{1}{2}}}\right). 
    \]

Finally, we sum the above over all off-diagonal pairs
$m_1\neq m_2$. Since $1\leq d\ll_\theta HN^{\theta-1}$,
there are at most $O_\theta(HN^{\theta-1})$ ordered pairs
$(m_1,m_2)$ with $|m_1-m_2|=d$. Consequently,
    \begin{align*}
    \sum_{m_1\neq m_2}\left|\sum_{h\in J}A(h;m_1,m_2)e(\phi(h;m_1,m_2))\right| &\ll_\theta N^{\frac{3}{2}}\sum_{1\leq d\ll_\theta HN^{\theta-1}}d^{\frac{1}{2}}+HN^{\frac{1}{2}}\sum_{1\leq d\ll_\theta HN^{\theta-1}}d^{-\frac{1}{2}} \\
    &\ll_\theta H^{\frac{3}{2}}N^{\frac{3\theta}{2}}. 
    \end{align*}
Combining with the diagonal contribution, we conclude that 
    \[
    \sum_{h\sim H}|U(h)|^2 \ll_\theta HN+H^{\frac{3}{2}}N^{\frac{3\theta}{2}}. 
    \]
The claim follows by inserting the above estimate into~\eqref{eq:intermediate frequencies B process bound}. 

\section{Large frequencies and close pairs}

\subsection{Close-pair counting}

We require only the following much weaker consequence of Poissonian pair correlation for the sequence $(\alpha n^\theta)_{n\in\NN}$. 

\begin{lemma}
\label{lem:large frequencies counting}
For $0<\theta<43/117$ and $H\geq N$, 
    \[
    \#\left\{n_1,n_2\sim N:\|\alpha(n_1^\theta-n_2^\theta)\|\leq\frac{1}{H}\right\} \ll_\theta N. 
    \]
\end{lemma}

\begin{proof}
Enlarging the dyadic ranges to $1\leq n_1,n_2\leq2N$, separating the diagonal contribution and using $1/H\leq2/(2N)$, the result follows from Theorem~\ref{thm:Radziwill-Shubin} with $s=2$. 
\end{proof}

\subsection{Proof of Proposition~\ref{prop:large frequencies}}
\label{sec:large frequencies proof}

We take the standard Fourier pair 
    \[
    w(x) \coloneqq \left(\frac{\sin(\pi x)}{\pi x}\right)^2 \quad \text{and} \quad \hat{w}(\xi) = \max\{1-|\xi|,0\}. 
    \]
Since 
    \[
    w\left(\frac{h}{4H}\right) \gg \1_{[-2H,2H]}(h), 
    \]
we have 
    \begin{align*}
    \CM_2(H,N;\theta) &= \sum_{h\sim H}|\CS(h,N;\theta)|^2 \\
    &\ll \sum_{h\in\ZZ}w\left(\frac{h}{4H}\right)|\CS(h,N;\theta)|^2 \\
    &= \sum_{n_1,n_2\sim N}\sum_{h\in\ZZ}w\left(\frac{h}{4H}\right)e(\alpha h(n_1^\theta-n_2^\theta)). 
    \end{align*}
By Poisson summation, 
    \[
    \CM_2(H,N;\theta) \ll H\sum_{n_1,n_2\sim N}\sum_{k\in\ZZ}\hat{w}\big(4H(k-\alpha(n_1^\theta-n_2^\theta))\big). 
    \]
Since $0\leq\hat{w}\leq1$ and $\hat{w}$ vanishes outside $(-1,1)$, at most one term in the inner sum is non-zero. Consequently,
    \[
    \CM_2(H,N;\theta) \ll H\#\left\{n_1,n_2\sim N:\|\alpha(n_1^\theta-n_2^\theta)\|<\frac{1}{4H}\right\} \ll_\theta HN, 
    \]
by Lemma~\ref{lem:large frequencies counting}. This completes the proof.

\section{From the second moment to counting problems}
\label{sec:RS}

\subsection{The Radziwi{\l}{\l}--Shubin machinery}

The connection between the second-moment problem and Poissonian pair correlation is more intrinsic than the appearance of the same exponential sums. Indeed, after smoothing and Fourier expansion, the Poissonian pair correlation problem for $(\alpha n^\theta)_{n\in\NN}$ reduces to estimating a weighted second moment of the form 
    \[
    \sum_h\hat{f}\left(\frac{h}{N}\right)\left|\sum_{n\leq N}e(\alpha hn^\theta)\right|^2, 
    \]
where $f$ is an even smooth compactly supported test function; see~\cite[Proposition~1.2]{RS24}. 

The Poissonian pair correlation statement itself is insufficient in the intermediate-frequency range. Instead, we use the more quantitative information produced within its proof. Following Radziwi{\l}{\l} and Shubin, we subject the original exponential sum to a sequence of transformations involving van der Corput's $B$- and $A$-processes, and then apply the Bombieri--Iwaniec double large sieve. The outcome is a reduction of the second-moment problem to two counting problems. These are estimated, respectively, using results of Robert--Sargos~\cite{RS06} and Cao--Zhai~\cite{CZ00}. We refer collectively to this chain of transformations, large-sieve reduction and counting estimates as the Radziwi{\l}{\l}--Shubin machinery. 

In the following, we collect the auxiliary results required for the argument, beginning with a form of van der Corput's $A$-process~\cite[Proposition~8.18]{IK04}. 

\begin{lemma}
\label{lem:van der Corput A process}
Let $f$ be a real function on $(a,b)$ and $Q$ be a positive integer. Then 
    \[
    \left|\sum_{a<n<b}e(f(n))\right|^2 \leq \left(1+\frac{b-a}{Q}\right)\sum_{|q|<Q}\left(1-\frac{|q|}{Q}\right)\sum_{a(q)<n<b(q)}e(f(n+q)-f(n)), 
    \]
where $a(q)\coloneqq\max\{a,a-q\}$ and $b(q)\coloneqq\min\{b,b-q\}$. 
\end{lemma}

We shall also use the standard sequence version of this inequality, which allows the summation interval to be enlarged by extending the sequence by zero.

We use the Bombieri--Iwaniec double large sieve in the form stated in~\cite[Lemma~8]{RS06}; cf.~\cite[Lemma~4.2]{RS24}. 

\begin{lemma}
\label{lem:double large sieve}
Let $a(k),b(\ell)$ be complex numbers with $|a(k)|,|b(\ell)|\leq1$, $u(k),v(\ell)$ be real numbers with $u(k),v(\ell)\ll1$ and $X\geq1$. Then 
    \[
    \sum_{k\leq K}\sum_{\ell\leq L}a(k)b(\ell)e(Xu(k)v(\ell)) \ll X^{\frac{1}{2}}\CB_1^{\frac{1}{2}}\CB_2^{\frac{1}{2}}, 
    \]
where 
    \[
    \CB_1 \coloneqq \sum_{\substack{1\leq k_1,k_2\leq K\\|u(k_1)-u(k_2)|\leq1/X}}1 \quad \text{and} \quad \CB_2 \coloneqq \sum_{\substack{1\leq\ell_1,\ell_2\leq L\\|v(\ell_1)-v(\ell_2)|\leq1/X}}1. 
    \]
\end{lemma}

After the application of the double large sieve, two counting problems remain. We record them in the form in which they arise in our argument. The first is given by 
    \begin{equation}
    \label{eq:RS B1 def}
    \CB_1 \coloneqq \#\left\{\eta_1,\eta_2\in\CN_D(H,N):\left|\eta_1^{1-\frac{1}{\theta}}-\eta_2^{1-\frac{1}{\theta}}\right|\leq\frac{Z^{1-\frac{1}{\theta}}}{X}\right\}, 
    \end{equation}
where 
    \[
    \CN_D(H,N) \coloneqq \left\{m_1^{-\frac{\theta}{1-\theta}}-m_2^{-\frac{\theta}{1-\theta}}:\alpha\theta H(2N)^{\theta-1}<m_i<2\alpha\theta HN^{\theta-1},m_2-m_1\sim D\right\}
    \]
is a multi-set counted with multiplicity, and 
    \[
    Z \coloneqq \frac{DN}{H^{\frac{1}{1-\theta}}}. 
    \]

Up to notation, this is exactly the counting problem treated by Radziwi{\l}{\l} and Shubin. Their estimate~\cite[(4.16)]{RS24}, obtained as a consequence of the result of Robert and Sargos~\cite[Theorem~2]{RS06}, therefore applies directly and gives the following lemma. 

\begin{lemma}
\label{lem:RS B1}
For $D,X\geq1$ and $\varepsilon>0$, 
    \[
    \CB_1 \ll_{\theta,\varepsilon} (HN^{\theta-1})^{2+\varepsilon}+\frac{DN^{1-\theta}}{HX}(HN^{\theta-1})^{4+\varepsilon}. 
    \]
\end{lemma}

The second counting problem is defined as follows. Let $H_1,H_2\geq1/2$ and $L\geq10$, and set 
    \begin{equation}
    \label{eq:RS l2 def}
    t_2(\ell,h_1,h_2) \coloneqq (\ell+h_1+h_2)^{\frac{1}{\theta}}-(\ell+h_1)^{\frac{1}{\theta}}-(\ell+h_2)^{\frac{1}{\theta}}+\ell^{\frac{1}{\theta}} 
    \end{equation}
and 
    \[
    T \coloneqq L^{\frac{1}{\theta}-2}H_1H_2. 
    \]
We consider 
    \begin{equation}
    \label{eq:RS B2 def}
    \CB_2 \coloneqq \#\left\{(\ell,\ell',h_1,h_1',h_2,h_2'):|t_2(\ell,h_1,h_2)-t_2(\ell',h_1',h_2')|\leq\frac{T}{X}\right\}, 
    \end{equation}
where $(\ell,\ell',h_1,h_1',h_2,h_2')$ ranges over 
    \[
    \ell,\ell' \asymp_\theta L, \quad |h_1|,|h_1'| \sim H_1 \quad \text{and} \quad |h_2|,|h_2'| \sim H_2. 
    \]

The corresponding estimates are given in~\cite[Lemma~4.4]{RS24}, based on the results of Cao and Zhai~\cite[Theorems~1 and~2]{CZ00}. These results require $1/\theta\notin\{0,1,2,3\}$, which is satisfied in the range $1/3<\theta<43/117$. We record the estimates in the form required here. 

\begin{lemma}
\label{lem:RS B2}
Let $1/3<\theta<43/117$, $H_1,H_2,L\geq10$ with $H_1\leq H_2$, $X\geq1$ and $\varepsilon>0$. Then, for sufficiently large $L$, 
    \begin{enumerate}[label=(\roman*)]
    \item if $H_2\leq L^{\frac{2}{3}-\varepsilon}$, then 
        \[
        \CB_2 \ll_{\theta,\varepsilon} L^{2\varepsilon}\left(LH_1H_2+\frac{(LH_1H_2)^2}{X}+\frac{H_1^2H_2^6}{L^2}+H_1^2H_2^{\frac{8}{3}}\right); 
        \]
    \item if $H_1L^\varepsilon<H_2\leq L^{1-\varepsilon}$ and $H_1H_2\leq L^{\frac{3}{2}-\varepsilon}$, then 
        \begin{align*}
        \CB_2 \ll_{\theta,\varepsilon} L^{2\varepsilon}\Bigg(&LH_1H_2+\frac{(LH_1H_2)^2}{X}+(LH_1^7H_2^9)^{\frac{1}{4}} \\
        &+\frac{H_1^4H_2^4}{L^2}+\left(\frac{L^4H_1^{15}H_2^{17}}{X}\right)^{\frac{1}{8}}+\left(\frac{L^4H_1^3H_2}{X}\right)^{\frac{1}{2}} \\
        &+(H_1^{13}H_2^{15})^{\frac{1}{6}}+\left(\frac{L^2H_1^8H_2^{10}}{X}\right)^{\frac{1}{4}}+\left(\frac{H_1^5H_2^6}{L}\right)^{\frac{1}{2}}\Bigg).
        \end{align*}
    \end{enumerate}
\end{lemma}

Compared with Radziwi{\l}{\l} and Shubin, we allow signed shifts, real scale parameters and a more general range for $\ell$ and $\ell'$. This formulation follows by translation of the base variables, dyadic subdivision, rounding of the scale parameters and the Cauchy--Schwarz inequality for the resulting spacing counts. Constant-factor changes in the scales are accommodated by taking a slightly smaller $\varepsilon$. 

Our goal is to control the off-diagonal contribution to the second moment arising from the main term in van der Corput's $B$-process. This initial application of the $B$-process corresponds to the first step in the proof of Proposition~1.3 of Radziwi{\l}{\l} and Shubin, and it has already been carried out in Section~\ref{sec:intermediate frequencies proof}. We recall the resulting problem as follows. 

For convenience, set 
    \[
    \Theta \coloneqq \frac{1}{1-\theta}
    \]
so that 
    \[
    \frac{\theta}{1-\theta} = \Theta-1 \quad \text{and} \quad \frac{2-\theta}{2(1-\theta)} = \frac{\Theta+1}{2}, 
    \]
and define 
    \[
    \eta(m_1,m_2) \coloneqq m_1^{1-\Theta}-m_2^{1-\Theta}. 
    \]
Note that $1<\Theta<2$ for $0<\theta<1/2$. We then write 
    \[
    U(H,N) \coloneqq c_\theta^2\sum_{h\sim H}h^\Theta\sum_{\substack{\alpha\theta h(2N)^{\theta-1}<m_1,m_2<\alpha\theta hN^{\theta-1}\\m_1\neq m_2}}\frac{1}{m_1^{\frac{\Theta+1}{2}}m_2^{\frac{\Theta+1}{2}}}e(-C_\theta h^\Theta\eta(m_1,m_2)), 
    \]
where $c_\theta,C_\theta>0$ are the constants arising in Section~\ref{sec:intermediate frequencies proof}. It remains to establish the following estimate. 

\begin{proposition}
\label{prop:RS}
For $1/3<\theta<43/117$ and $N^{2-3\theta}\ll_\theta H\leq N$, 
    \[
    U(H,N) \ll_\theta HN. 
    \]
\end{proposition}

This estimate is the analogue of Proposition~1.4 of Radziwi{\l}{\l} and Shubin. Their proposition seeks an $o(1)$-bound for a normalised sum over dyadic parameters, allowing the two underlying length parameters to differ. In our setting, both variables lie in the same dyadic range $n\sim N$, and we seek a quantitative bound for the off-diagonal contribution in terms of $H$ and $N$. We therefore follow their argument while keeping track of this dependence throughout. The proof of Proposition~\ref{prop:RS} is carried out in Sections~\ref{sec:RS transformation}--\ref{sec:RS completion}, following the reductions described above. 

\subsection{Transformation of the off-diagonal term}
\label{sec:RS transformation}

The contribution to $U(H,N)$ from pairs with $|m_1-m_2|=1$ is, by the estimates in Section~\ref{sec:intermediate frequencies proof}, $O_\theta(N^{3/2}+HN^{1/2})=O_\theta(HN)$, since $H\gg_\theta N^{2-3\theta}$. We may therefore restrict our attention to pairs with
$|m_1-m_2|\geq2$. By symmetry, partial summation in $h$ and conjugation, it suffices to show that
    \[
    \sum_{m_1<m_2}\frac{1}{m_1^{\frac{\Theta+1}{2}}m_2^{\frac{\Theta+1}{2}}}\sum_{h\in I(m_1,m_2)}e(C_\theta h^\Theta\eta(m_1,m_2)) \ll_\theta \frac{N}{H^{\Theta-1}},
    \]
uniformly for $\tilde H\in[H,2H]$, where $I(m_1,m_2)$ denotes the (possibly empty) subinterval of $(H,\tilde H]$ on which
    \[
    \alpha\theta h(2N)^{\theta-1} < m_1 < m_2 < \alpha\theta hN^{\theta-1}. 
    \]

Suppressing the dependence on $m_1,m_2$, we take
    \[
    f(x) \coloneqq C_\theta\eta x^\Theta. 
    \]
Recall from~\eqref{eq:intermediate frequencies eta size} that
    \[
    \eta \asymp_\theta \frac{dN}{H^\Theta},
    \]
where $d\coloneqq m_2-m_1$. For $x\in[H,2H]$, we therefore have 
    \[
    f''(x) \asymp_\theta \frac{dN}{H^2}, \quad f^{(3)}(x) \ll_\theta \frac{dN}{H^3} \quad \text{and} \quad f^{(4)}(x) \ll_\theta \frac{dN}{H^4}. 
    \]
Thus, Lemma~\ref{lem:van der Corput B process} applies with $\Lambda\asymp_\theta dN/H^2$, yielding 
    \[
    \sum_{h\in I}e(f(h)) = \sum_{f'(a)<\ell<f'(b)}f''(x_\ell)^{-\frac{1}{2}}e\left(f(x_\ell)-\ell x_\ell+\frac{1}{8}\right)+R, 
    \]
where $a,b$ are the endpoints of $I$ and $x_\ell$ is the unique solution to $f'(x_\ell)=\ell$. The error term satisfies
    \[
    R \ll_\theta \frac{H}{(dN)^{\frac{1}{2}}}+\log\left(\frac{dN}{H}+2\right) \ll_\theta \frac{H}{(dN)^{\frac{1}{2}}},
    \]
since $d\ll_\theta HN^{\theta-1}$ and $H\gg_\theta N^{2-3\theta}$. A direct calculation gives
    \[
    x_\ell = \left(\frac{\ell}{C_\theta\Theta\eta}\right)^{\frac{1}{\Theta-1}}, \quad f(x_\ell)-\ell x_\ell = -C_\Theta\ell^{\frac{1}{\theta}}\eta^{1-\frac{1}{\theta}} \quad \text{and} \quad f''(x_\ell)^{-\frac{1}{2}} = \frac{c_\Theta\ell^{\frac{1}{2\theta}-1}}{\eta^{\frac{1}{2\theta}-\frac{1}{2}}},
    \]
for suitable constants $c_\Theta,C_\Theta>0$. Consequently,
    \[
    \sum_{h\in I}e(C_\theta\eta h^\Theta) = \frac{c_\Theta}{\eta^{\frac{1}{2\theta}-\frac{1}{2}}}\sum_{C_\theta\Theta\eta a^{\Theta-1}<\ell<C_\theta\Theta\eta b^{\Theta-1}}\ell^{\frac{1}{2\theta}-1}e\left(-C_\Theta\ell^{\frac{1}{\theta}}\eta^{1-\frac{1}{\theta}}+\frac{1}{8}\right)+O_\theta\left(\frac{H}{(dN)^{\frac{1}{2}}}\right). 
    \]

Since $m_1,m_2\asymp_\theta HN^{\theta-1}$ and there are $O_\theta(HN^{\theta-1})$ pairs with a prescribed difference $d$, the total contribution of the error term is bounded, up to a constant depending on $\theta$, by
    \begin{align*}
    \frac{H}{N^{\frac{1}{2}}}\sum_{m_1<m_2}\frac{1}{m_1^{\frac{\Theta+1}{2}}m_2^{\frac{\Theta+1}{2}}d^{\frac{1}{2}}} &\ll_\theta \frac{H}{N^{\frac{1}{2}}(HN^{\theta-1})^\Theta}\sum_{1\leq d\ll_\theta HN^{\theta-1}}d^{-\frac{1}{2}} \\
    &\ll_\theta H^{\frac{3}{2}-\Theta}N^{\frac{\theta}{2}} \\
    &\leq \frac{N^{\frac{\theta+1}{2}}}{H^{\Theta-1}}, 
    \end{align*}
which is negligible. Ignoring the constant factor $e(1/8)$ of modulus one, we henceforth restrict our attention to the main term contribution
    \[
    V(H,N) \coloneqq c_\Theta\sum_{m_1<m_2}\frac{1}{m_1^{\frac{\Theta+1}{2}}m_2^{\frac{\Theta+1}{2}}\eta^{\frac{1}{2\theta}-\frac{1}{2}}}\sum_{C_\theta\Theta\eta a^{\Theta-1}<\ell<C_\theta\Theta\eta b^{\Theta-1}}\ell^{\frac{1}{2\theta}-1}e\left(-C_\Theta\ell^{\frac{1}{\theta}}\eta^{1-\frac{1}{\theta}}\right), 
    \]
noting that $a,b\asymp H$ may depend on $m_1,m_2$. Again, it suffices to show that 
    \begin{equation}
    \label{eq:RS V(H,N) requirement}
    V(H,N) \ll_\theta \frac{N}{H^{\Theta-1}}. 
    \end{equation}

\subsection{Reduction via the double large sieve}

We decompose $d=m_2-m_1$ into dyadic ranges. On each such range, we apply partial summation to the inner sum of $V(H,N)$, followed by two applications of van der Corput's $A$-process. 

For $D=2^j\ll HN^{\theta-1}$, let $V_D(H,N)$ be the restriction of $V(H,N)$ to $d=m_2-m_1\sim D$. Then 
    \[
    V(H,N) \ll_\theta \sum_{D=2^j\ll_\theta HN^{\theta-1}}|V_D(H,N)|. 
    \]
Put
    \[
    L \coloneqq \frac{DN}{H} \ll_\theta N^\theta 
    \]
and recall that $Z=DN/H^\Theta$. For $d\sim D$, we have
    \begin{equation}
    \label{eq:RS eta range}
    \eta \asymp_\theta Z,
    \end{equation}
and so
    \[
    \ell \asymp_\theta \eta H^{\Theta-1} \asymp_\theta L.
    \]
For each pair $(m_1,m_2)$, let $J(m_1,m_2)$ be a subinterval of the original summation range of $\ell$ on which the absolute value of the unweighted exponential sum is maximal, and write
    \[
    V_1(D) \coloneqq \sum_{\substack{m_1<m_2\\d\sim D}}\left|\sum_{\ell\in J(m_1,m_2)}e\left(-C_\Theta\ell^{\frac{1}{\theta}}\eta^{1-\frac{1}{\theta}}\right)\right|^2. 
    \]
By partial summation in $\ell$, followed by the Cauchy--Schwarz inequality, and using the fact that there are
$O_\theta(DHN^{\theta-1})$ pairs with $d\sim D$, we obtain
    \begin{align*}
    V_D(H,N) &\ll_\theta \frac{L^{\frac{1}{2\theta}-1}(DHN^{\theta-1})^{\frac{1}{2}}}{(HN^{\theta-1})^{\Theta+1}Z^{\frac{1}{2\theta}-\frac{1}{2}}}V_1(D)^{\frac{1}{2}} \\
    &= \frac{N^{1-\frac{\theta}{2}}}{H^{\Theta-\frac{1}{2}}}V_1(D)^{\frac{1}{2}}.
    \end{align*}

For bounded $L$, the trivial estimate
    \[
    V_1(D) \ll_\theta DHL^2N^{\theta-1} 
    \]
gives $V_D(H,N)\ll_\theta H^{\frac{3}{2}-\Theta}L^{\frac{3}{2}}$, which is satisfactory. We may therefore assume that $L$ is sufficiently large. We estimate $V_1(D)$ by two applications of van der Corput's $A$-process. Define 
    \[
    Q_1 \coloneqq \lfloor L^{\kappa_1}\rfloor
    \]
for some $\kappa_1\in(0,1)$ to be chosen later. For $|q_1|<Q_1$, let 
    \[
    J_{q_1}(m_1,m_2) \coloneqq \{\ell:\ell,\ell+q_1\in J(m_1,m_2)\}
    \]
and 
    \[
    t_1(\ell,q_1) \coloneqq (\ell+q_1)^{\frac{1}{\theta}}-\ell^{\frac{1}{\theta}}. 
    \]
By Lemma~\ref{lem:van der Corput A process}, 
    \begin{align*}
    \left|\sum_{\ell\in J}e\left(-C_\Theta\ell^{\frac{1}{\theta}}\eta^{1-\frac{1}{\theta}}\right)\right|^2 &\ll_\theta \frac{L}{Q_1}\sum_{|q_1|<Q_1}\left|\sum_{\ell\in J_{q_1}}e\left(-C_\Theta\eta^{1-\frac{1}{\theta}}t_1(\ell,q_1)\right)\right| \\
    &\ll_\theta \frac{L^2}{Q_1}+\frac{L}{Q_1}\sum_{0<|q_1|<Q_1}\left|\sum_{\ell\in J_{q_1}}e\left(-C_\Theta\eta^{1-\frac{1}{\theta}}t_1(\ell,q_1)\right)\right|. 
    \end{align*}
Summing over $m_1,m_2$, we obtain 
    \[
    V_1(D) \ll_\theta \frac{DHL^2N^{\theta-1}}{Q_1}+\frac{L}{Q_1}\sum_{\substack{m_1<m_2\\d\sim D}}\sum_{0<|q_1|<Q_1}\left|\sum_{\ell\in J_{q_1}(m_1,m_2)}e\left(-C_\Theta\eta^{1-\frac{1}{\theta}}t_1(\ell,q_1)\right)\right|. 
    \]
Since there are $O_\theta(DHN^{\theta-1}Q_1)$ triples $(m_1,m_2,q_1)$ in the summation ranges, by the Cauchy--Schwarz inequality, 
    \[
    V_1(D) \ll_\theta \frac{DHL^2N^{\theta-1}}{Q_1}+\frac{L(DHN^{\theta-1})^{\frac{1}{2}}}{Q_1^{\frac{1}{2}}}V_2(D)^{\frac{1}{2}}, 
    \]
where 
    \[
    V_2(D) \coloneqq \sum_{\substack{m_1<m_2\\d\sim D}}\sum_{0<|q_1|<Q_1}\left|\sum_{\ell\in J_{q_1}(m_1,m_2)}e\left(-C_\Theta\eta^{1-\frac{1}{\theta}}t_1(\ell,q_1)\right)\right|^2. 
    \]
Similarly, define
    \[
    Q_2 \coloneqq \lfloor L^{\kappa_2}\rfloor 
    \]
for some $\kappa_2\in(0,1)$ to be chosen later. For $|q_2|<Q_2$, let
    \[
    J_{q_1,q_2}(m_1,m_2) \coloneqq \{\ell:\ell,\ell+q_1,\ell+q_2,\ell+q_1+q_2\in J(m_1,m_2)\}. 
    \]
Applying the $A$-process a second time, extending each summand by zero to a common interval of length $O_\theta(L)$, separating the contribution from $q_2=0$ and summing over $m_1,m_2,q_1$, we obtain
    \[
    V_2(D) \ll_\theta \frac{DHL^2N^{\theta-1}Q_1}{Q_2}+\frac{L}{Q_2}|W(D)|, 
    \]
where
    \[
    W(D) \coloneqq \sum_{\substack{m_1<m_2\\d\sim D}}\sum_{0<|q_1|<Q_1}\sum_{0<|q_2|<Q_2}\left(1-\frac{|q_2|}{Q_2}\right)\sum_{\ell\in J_{q_1,q_2}(m_1,m_2)}e\left(-C_\Theta\eta^{1-\frac{1}{\theta}}t_2(\ell,q_1,q_2)\right), 
    \]
with $t_2$ as defined in~\eqref{eq:RS l2 def}. By back substitution and simplification, we end up with 
    \begin{equation}
    \label{eq:RS V_D(H,N) bound}
    V_D(H,N) \ll_\theta \frac{H^{\frac{3}{2}-\Theta}L^{\frac{3}{2}}}{Q_1^{\frac{1}{2}}}+\frac{H^{\frac{3}{2}-\Theta}L^{\frac{3}{2}}}{Q_2^{\frac{1}{4}}}+\frac{LN^{\frac{1}{2}-\frac{\theta}{4}}}{H^{\Theta-1}(Q_1Q_2)^{\frac{1}{4}}}|W(D)|^{\frac{1}{4}}. 
    \end{equation}

We now use the double large sieve to estimate $W(D)$. Note that $Q_i\ll L\ll N$. By dyadic pigeonholing, there exist $\tilde Q_i\leq Q_i$, $i=1,2$, each of the form $2^j$ with $j\geq-1$, such that
    \[
    W(D) \ll_\theta N^{o(1)}\Bigg|\sum_{\substack{m_1<m_2\\d\sim D}}\sum_{\substack{|q_1|\sim\tilde Q_1\\|q_1|<Q_1}}\sum_{\substack{|q_2|\sim\tilde Q_2\\|q_2|<Q_2}}\left(1-\frac{|q_2|}{Q_2}\right)\sum_{\ell\in J_{q_1,q_2}(m_1,m_2)}e\left(-C_\Theta\eta^{1-\frac{1}{\theta}}t_2(\ell,q_1,q_2)\right)\Bigg|. 
    \]
Here the range of summation over $\ell$ depends on $m_1,m_2,q_1,q_2$. By Fourier completion of the four interval indicators defining $J_{q_1,q_2}(m_1,m_2)$ on a common cyclic group of order $\asymp_\theta L$, we may separate the dependence on $(m_1,m_2)$ and $(\ell,q_1,q_2)$ at a cost $L^{o(1)}\ll N^{o(1)}$. Thus, for some $1$-bounded coefficients $a(m_1,m_2)$ and $b(\ell,q_1,q_2)$,
    \[
    W(D) \ll_\theta N^{o(1)}\Bigg|\sum_{\substack{m_1<m_2\\d\sim D}}a(m_1,m_2)\sum_{\substack{|q_1|\sim\tilde Q_1\\|q_2|\sim\tilde Q_2\\\ell\asymp_\theta L}}b(\ell,q_1,q_2)e\left(-C_\Theta\eta^{1-\frac{1}{\theta}}t_2(\ell,q_1,q_2)\right)\Bigg|,
    \]
where the factor $1-|q_2|/Q_2$ and the restrictions $|q_i|<Q_i$
are absorbed into $b(\ell,q_1,q_2)$. Put
    \[
    T \coloneqq L^{\frac{1}{\theta}-2}\tilde Q_1\tilde Q_2.
    \]
By two applications of the mean value theorem, 
    \[
    |t_2(\ell,q_1,q_2)| \asymp_\theta T,
    \]
and recall from~\eqref{eq:RS eta range} that $\eta\asymp_\theta Z$. We apply Lemma~\ref{lem:double large sieve} with 
    \[
    u(m_1,m_2) \coloneqq \left(\frac{\eta(m_1,m_2)}{Z}\right)^{1-\frac{1}{\theta}}, \quad v(\ell,q_1,q_2) \coloneqq -\frac{t_2(\ell,q_1,q_2)}{T}
    \]
and 
    \[
    X \coloneqq C_\Theta Z^{1-\frac{1}{\theta}}T, 
    \]
which satisfies 
    \[
    X = C_\Theta\frac{H\tilde Q_1\tilde Q_2}{L} \gg_\theta \frac{H}{N^\theta} \gg_\theta N^{2-4\theta} 
    \]
and hence $X\geq1$ for all sufficiently large $N$, obtaining 
    \begin{equation}
    \label{eq:RS W(D) bound}
    W(D) \ll_\theta N^{o(1)}(X\CB_1\CB_2)^{\frac{1}{2}}, 
    \end{equation}
where $\CB_1$ and $\CB_2$ are defined as in~\eqref{eq:RS B1 def} and~\eqref{eq:RS B2 def} (with $(H_i,h_i,h_i')\mapsto(\tilde Q_i,q_i,q_i')$), respectively. 

\subsection{Spacing estimates}

Following Radziwi{\l}{\l} and Shubin, we now choose 
    \[
    \kappa_1 = \frac{12}{43} \quad \text{and} \quad \kappa_2 = \frac{24}{43}, 
    \]
so that
    \[
    Q_1 \asymp L^{\frac{12}{43}} \quad \text{and} \quad Q_2 \asymp L^{\frac{24}{43}}. 
    \]
This choice balances the two differencing errors against the contribution arising from the term $(H_1^{13}H_2^{15})^{1/6}$ in Lemma~\ref{lem:RS B2} (ii). Since $H\gg_\theta N^{2-3\theta}$ and $L\ll_\theta N^\theta$, we have
    \begin{equation}
    \label{eq:RS H L relation}
    H \gg_\theta L^{\frac{2-3\theta}{\theta}} \gg L^{\frac{105}{43}},
    \end{equation}
where the last comparison follows from $\theta<43/117$.

By Lemma~\ref{lem:RS B1},
    \[
    X\CB_1 \ll_\theta N^{o(1)}\left(H^2N^{2\theta-2}X+DH^3N^{3\theta-3}\right). 
    \]
Since $D=HL/N$ and $X\ll_\theta HQ_1Q_2/L\ll HL^{-7/43}$, we obtain
    \[
    X\CB_1 \ll_\theta N^{o(1)}\left(\frac{H^3N^{2\theta-2}}{L^{\frac{7}{43}}}+H^4LN^{3\theta-4}\right).
    \]
The ratio of the second term to the first is
    \[
    HL^{\frac{50}{43}}N^{\theta-2} \ll_\theta N^{-1+\frac{93}{43}\theta} \ll 1.
    \]
Consequently,
    \begin{equation}
    \label{eq:RS B1 bound}
    X\CB_1 \ll_\theta H^3L^{-\frac{7}{43}}N^{2\theta-2+o(1)}. 
    \end{equation}

By symmetry in the definition of $\CB_2$, we may assume that $\tilde Q_1\leq\tilde Q_2$, with $\tilde Q_i\leq Q_i$. To accommodate bounded shift parameters, note that
    \[
    t_2(32\ell,32q_1,32q_2) = 32^{\frac{1}{\theta}}t_2(\ell,q_1,q_2). 
    \]
Thus, dilating all the variables by $32$, we may apply
Lemma~\ref{lem:RS B2} at the scales $32L,32\tilde Q_1,32\tilde Q_2$, with $X$ unchanged. This ensures that the lower restrictions on the shift parameters are satisfied and affects the resulting bounds only by constant factors. For sufficiently small $\varepsilon>0$, we split into the cases
    \[
    \tilde Q_1(32L)^\varepsilon\geq\tilde Q_2 \quad \text{and} \quad \tilde Q_1(32L)^\varepsilon<\tilde Q_2, 
    \]
according to the two parts of Lemma~\ref{lem:RS B2}. 

In the first case, we have $\tilde Q_2\ll L^{12/43+\varepsilon}$, so Lemma~\ref{lem:RS B2} (i) applies at the dilated scales for sufficiently small $\varepsilon>0$ and sufficiently large $L$. Using $X\asymp_\theta H\tilde Q_1\tilde Q_2/L$ and~\eqref{eq:RS H L relation}, we obtain
    \begin{align*}
    \CB_2 &\ll_{\theta,\varepsilon} L^{O(\varepsilon)}\left(LQ_1^2+\frac{L^3Q_1^2}{H}+\frac{Q_1^8}{L^2}+Q_1^{\frac{14}{3}}\right) \\
    &\ll_{\theta,\varepsilon} L^{O(\varepsilon)}\left(L^{\frac{67}{43}}+L^{\frac{48}{43}}+L^{\frac{10}{43}}+L^{\frac{56}{43}}\right) \\
    &\ll L^{2+O(\varepsilon)}. 
    \end{align*}

In the second case, Lemma~\ref{lem:RS B2} (ii) applies at the dilated scales for sufficiently small $\varepsilon>0$ and sufficiently large $L$, since
    \[
    \tilde Q_2\leq L^{\frac{24}{43}} \quad \text{and} \quad \tilde Q_1\tilde Q_2\leq L^{\frac{36}{43}}.
    \]
Using $X\asymp_\theta H\tilde Q_1\tilde Q_2/L$, $\tilde Q_i\leq Q_i$ and~\eqref{eq:RS H L relation}, each of the nine terms in Lemma~\ref{lem:RS B2} (ii), excluding the factor $L^{2\varepsilon}$, is $O_\theta(L^2)$, giving
    \[
    \CB_2 \ll_{\theta,\varepsilon} L^{2+O(\varepsilon)}. 
    \]
In either case, combining the estimate for $\CB_2$ with~\eqref{eq:RS B1 bound}, we obtain 
    \begin{equation}
    \label{eq:RS spacing bound}
    X\CB_1\CB_2 \ll_{\theta,\varepsilon} H^3L^{\frac{79}{43}}N^{2\theta-2+\varepsilon}, 
    \end{equation}
for any $\varepsilon>0$, after adjusting $\varepsilon$. 

\subsection{Completion of the proof of Proposition~\ref{prop:RS}}
\label{sec:RS completion}

Combining~\eqref{eq:RS W(D) bound} with~\eqref{eq:RS spacing bound} gives
    \[
    W(D) \ll_{\theta,\varepsilon} N^\varepsilon H^{\frac{3}{2}}L^{\frac{79}{86}}N^{\theta-1}.
    \]
Inserting this into~\eqref{eq:RS V_D(H,N) bound}, together with our choices of $Q_1$ and $Q_2$, we obtain
    \[
    V_D(H,N) \ll_{\theta,\varepsilon} H^{\frac{3}{2}-\Theta}L^{\frac{117}{86}}+H^{\frac{11}{8}-\Theta}L^{\frac{351}{344}}N^{\frac{1}{4}+\varepsilon}. 
    \]
The bounded-$L$ blocks treated earlier also satisfy this estimate. Since both powers of $L$ are positive, summing geometrically over $D$ and using $L\ll_\theta N^\theta$ gives 
    \[
    V(H,N) \ll_{\theta,\varepsilon} H^{\frac{3}{2}-\Theta}N^{\frac{117}{86}\theta}+H^{\frac{11}{8}-\Theta}N^{\frac{1}{4}+\frac{351}{344}\theta+\varepsilon}. 
    \]
Finally, since $H\leq N$,
    \[
    V(H,N) \ll_{\theta,\varepsilon} \frac{N}{H^{\Theta-1}}\left(N^{\frac{117}{86}\theta-\frac{1}{2}}+N^{\frac{351}{344}\theta-\frac{3}{8}+\varepsilon}\right). 
    \]
Both powers of $N$ are negative for $\theta<43/117$ and sufficiently small $\varepsilon>0$. This establishes~\eqref{eq:RS V(H,N) requirement} and completes the proof of Proposition~\ref{prop:RS}. 

\subsection{Proof of Proposition~\ref{prop:extended frequencies}}

This follows immediately by inserting the estimate from Proposition~\ref{prop:RS} into the treatment of the off-diagonal contribution in Section~\ref{sec:intermediate frequencies proof}. 

\section{Discrepancy bound and proof of Theorem~\ref{thm:discrepancy}}
\label{sec:discrepancy}

We use the following specialisation of the Erd\H{o}s--Tur\'{a}n inequality for the discrepancy of the $k$-fold sum of the sequence $(\alpha n^\theta)_{n\in\NN}$. 

\begin{lemma}[Erd\H{o}s--Tur\'{a}n inequality]
\label{lem:Erdos-Turan}
Let $k,M,G\in\NN$ and $0<\theta<1/2$. Then 
    \[
    \CD_k(M;\theta) \ll \frac{1}{G}+\frac{1}{M^k}\sum_{g\leq G}\frac{1}{g}\left|\sum_{1\leq m\leq M}e(\alpha gm^\theta)\right|^k. 
    \]
\end{lemma}

\begin{proof}
This follows directly from the standard Erd\H{o}s--Tur\'{a}n inequality for discrepancy (see, for example,~\cite[Chapter~2, Theorem~2.5]{KN74}) and the identity $e(x+y)=e(x)e(y)$. 
\end{proof}

For the definition of an exponent pair, we refer to~\cite[Section~3.3]{GK91}. Let $(\kappa,\lambda)$ be an exponent pair. The phase $f(x)\coloneqq\alpha hx^\theta$ under consideration belongs to the class of functions covered by the exponent-pair formalism, since 
    \[
    f'(x) = \frac{\alpha\theta h}{x^{1-\theta}}.
    \]
By the defining property of an exponent pair, we have 
    \begin{equation}
    \label{eq:discrepancy exponent pair bound}
    \CS(h,N;\theta) \ll_{\theta,\kappa,\lambda} h^\kappa N^{\lambda-\kappa(1-\theta)}+\frac{N^{1-\theta}}{h}. 
    \end{equation}

We now prove the main discrepancy theorem.

\begin{proof}[Proof of Theorem~\ref{thm:discrepancy}]
In view of Lemma~\ref{lem:Erdos-Turan}, we seek an upper bound for
    \[
    \sum_{g\leq G}\frac{1}{g}\left|\sum_{1\leq m\leq M}e(\alpha gm^\theta)\right|^k. 
    \]
To this end, we first estimate the dyadic moment $\CM_k(H,N;\theta)$. Let $c_\theta>0$ be the constant given in Lemma~\ref{lem:small frequencies pointwise first}. If
    \[
    H \leq \frac{c_\theta}{2}N^{1-\theta},
    \]
then the lemma gives 
    \[
    \max_{h\sim H}|\CS(h,N;\theta)| \ll_\theta \frac{N^{1-\theta}}{H},
    \]
and hence
    \[
    \CM_k(H,N;\theta) \ll_{k,\theta} H^{1-k}N^{k(1-\theta)}.
    \]
Otherwise, $H\gg_\theta N^{1-\theta}$, and~\eqref{eq:discrepancy exponent pair bound} gives
    \[
    \max_{h\sim H}|\CS(h,N;\theta)| \ll_{\theta,\kappa,\lambda} H^\kappa N^{\lambda-\kappa(1-\theta)}.
    \]
Moreover, Theorem~\ref{thm:second moment} yields
    \[
    \CM_2(H,N;\theta) \ll_\theta HN.
    \]
Thus, by $L^\infty$-$L^2$ interpolation,
    \begin{align*}
    \CM_k(H,N;\theta) &\leq \left(\max_{h\sim H}|\CS(h,N;\theta)|\right)^{k-2}\CM_2(H,N;\theta) \\
    &\ll_{k,\theta,\kappa,\lambda} H^{1+\kappa(k-2)}N^{1+(k-2)(\lambda-\kappa(1-\theta))}.
    \end{align*}
Combining the two cases, we obtain
    \begin{equation}
    \label{eq:discrepancy dyadic moment}
    \CM_k(H,N;\theta) \ll_{k,\theta,\kappa,\lambda} H^{1-k}N^{k(1-\theta)}+H^{1+\kappa(k-2)}N^{1+(k-2)(\lambda-\kappa(1-\theta))}
    \end{equation}
uniformly for $H,N\geq1$.

We next decompose the range $1\leq m\leq M$ into dyadic ranges. For integral $H$, Minkowski's inequality gives 
    \[
    \left(\sum_{h\sim H}\left|\sum_{m\leq M}e(\alpha hm^\theta)\right|^k\right)^{\frac{1}{k}} \leq H^{\frac{1}{k}}+\sum_{N=M/2^j\leq M/2}\CM_k(H,N;\theta)^{\frac{1}{k}}. 
    \]
Inserting~\eqref{eq:discrepancy dyadic moment}, summing the resulting geometric series and using $\lambda-\kappa(1-\theta)\geq0$, we obtain
    \begin{equation}
    \label{eq:discrepancy moment partial sums}
    \sum_{h\sim H}\left|\sum_{m\leq M}e(\alpha hm^\theta)\right|^k \ll_{k,\theta,\kappa,\lambda} H^{1-k}M^{k(1-\theta)}+H^{1+\kappa(k-2)}M^{1+(k-2)(\lambda-\kappa(1-\theta))}. 
    \end{equation}

We now decompose the frequency range into dyadic ranges, getting 
    \[
    \sum_{g\leq G}\frac{1}{g}\left|\sum_{m\leq M}e(\alpha gm^\theta)\right|^k \leq \left|\sum_{m\leq M}e(\alpha m^\theta)\right|^k+\sum_{H=2^j\leq G}\frac{1}{H}\sum_{h\sim H}\left|\sum_{m\leq M}e(\alpha hm^\theta)\right|^k.
    \]
By Lemma~\ref{lem:small frequencies pointwise first} with $h=1$, we have $\CS(1,N;\theta)\ll_\theta N^{1-\theta}$ for all $N\geq1$, upon enlarging the implied constant if necessary. A dyadic decomposition therefore gives 
    \[
    \left|\sum_{m\leq M}e(\alpha m^\theta)\right| \ll_\theta M^{1-\theta}.
    \]
Combining this with~\eqref{eq:discrepancy moment partial sums},
we obtain
    \[
    \sum_{g\leq G}\frac{1}{g}\left|\sum_{m\leq M}e(\alpha gm^\theta)\right|^k \ll_{k,\theta,\kappa,\lambda} M^{k(1-\theta)}+M^{1+(k-2)(\lambda-\kappa(1-\theta))}\sum_{H=2^j\leq G}
    H^{\kappa(k-2)}. 
    \]
For $k=2$, the sum over $H$ is $O(\log(2G))$, and hence
Lemma~\ref{lem:Erdos-Turan} gives 
    \[
    \CD_2(M;\theta) \ll_\theta \frac{1}{G}+\frac{1}{M^{2\theta}}+\frac{\log(2G)}{M}. 
    \]
Taking $G=M$, the first and third terms are negligible compared with $M^{-2\theta}$ since $\theta<1/2$. Thus,
    \[
    \CD_2(M;\theta) \ll_\theta M^{-2\theta},
    \]
as required. For $k>2$ and $\kappa>0$, we have 
    \[
    \sum_{H=2^j\leq G}H^{\kappa(k-2)} \ll_{k,\kappa} G^{\kappa(k-2)}. 
    \]
Consequently, by Lemma~\ref{lem:Erdos-Turan},
    \begin{equation}
    \label{eq:discrepancy before optimisation}
    \CD_k(M;\theta) \ll_{k,\theta,\kappa,\lambda} \frac{1}{G}+M^{-k\theta}+G^{\kappa(k-2)}M^{1-k+(k-2)(\lambda-\kappa(1-\theta))}.
    \end{equation}
Balancing the first and third terms, we take
$G=\lfloor M^\sigma\rfloor$, where
    \[
    \sigma \coloneqq \frac{k-1-(k-2)(\lambda-\kappa(1-\theta))}
    {1+\kappa(k-2)}. 
    \]
Substituting this choice into~\eqref{eq:discrepancy before optimisation},
we obtain
    \[
    \CD_k(M;\theta) \ll_{k,\theta,\kappa,\lambda} M^{-k\theta}+M^{-\sigma},
    \]
which yields the required bound. Finally, for $\kappa=0$, the case of the trivial exponent pair $(0,1)$ follows from the stronger bound obtained by taking the classical pair $(1/2,1/2)$. 
\end{proof}

\bibliographystyle{amsplain}
\bibliography{references}

\end{document}